\documentclass[a4paper,12pt]{amsart}
\usepackage[T1]{fontenc}
\usepackage[utf8]{inputenc}
\usepackage{lmodern}
\usepackage{amsmath,amssymb,mathrsfs,mathtools}
\usepackage[shortlabels]{enumitem}
\usepackage{xcolor}
\usepackage{aliascnt}
\usepackage[colorlinks=true,linkcolor=blue!50!black,citecolor=green!40!black,urlcolor=blue!60!black]{hyperref}
\usepackage[capitalize,nameinlink,noabbrev]{cleveref}
\usepackage{todonotes}
\usepackage{bm}
\usepackage{comment}

\usepackage[normalem]{ulem}
\definecolor{rojooscuro}{RGB}{150,0,0}

\newcommand{\In}{\operatorname{In}}
\newcommand{\GL}{\operatorname{GL}}
\newcommand{\Stab}{\operatorname{Stab}}

\def\codim{\operatorname{codim}}

\def\ord{\operatorname{ord}}

\newcommand{\supp}{\operatorname{supp}}

\newcommand{\RR}{\mathbb{R}}

\newcommand{\CC}{\mathbb{C}}

\newcommand{\ZZ}{\mathbb{Z}}

\newcommand{\N}{\mathbb{N}}

\newcommand{\co}{\circ}

\newcommand{\Ascr}{\mathscr{A}}

\newcommand{\Kscr}{\mathscr{K}}
\newcommand{\Lscr}{\mathscr{L}}

\newcommand{\Rscr}{\mathscr{R}}

\newcommand{\Nbb}{\mathbb{N}}

\newcommand{\mfrak}{\mathfrak{m}}

\newcommand{\Ccal}{\mathcal{C}}

\newcommand{\Ocal}{\mathcal{O}}

\newcommand{\Xbm}{\bm{X}}

\newcommand{\abm}{\bm{a}}
\newcommand{\bbm}{\bm{b}}

\newcommand{\ebm}{\bm{e}}

\newcommand{\kbm}{\bm{k}}

\newcommand{\tbm}{\bm{t}}

\newcommand{\xbm}{\bm{x}}
\newcommand{\ybm}{\bm{y}}

\makeatletter
\newcommand{\tpitchfork}{%
  \vbox{
    \baselineskip\z@skip
    \lineskip-.52ex
    \lineskiplimit\maxdimen
    \m@th
    \ialign{##\crcr\hidewidth\smash{$-$}\hidewidth\crcr$\pitchfork$\crcr}
  }%
}
\makeatother

\theoremstyle{plain}
\newtheorem{theorem}{Theorem}[section]

\newaliascnt{lemma}{theorem}
\newtheorem{lemma}[lemma]{Lemma}
\aliascntresetthe{lemma}

\newaliascnt{corollary}{theorem}
\newtheorem{corollary}[corollary]{Corollary}
\aliascntresetthe{corollary}

\newaliascnt{proposition}{theorem}
\newtheorem{proposition}[proposition]{Proposition}
\aliascntresetthe{proposition}

\newaliascnt{question}{theorem}

\aliascntresetthe{question}

\newaliascnt{thm}{theorem}

\aliascntresetthe{thm}

\newaliascnt{lem}{theorem}

\aliascntresetthe{lem}

\newaliascnt{cor}{theorem}

\aliascntresetthe{cor}

\newaliascnt{prop}{theorem}

\aliascntresetthe{prop}
\Crefname{lemma}{Lemma}{Lemmas}
\crefname{lemma}{Lemma}{Lemmas}
\Crefname{proposition}{Proposition}{Propositions}
\crefname{proposition}{Proposition}{Propositions}
\Crefname{corollary}{Corollary}{Corollaries}
\crefname{corollary}{Corollary}{Corollaries}

\newaliascnt{diagram}{equation}
\aliascntresetthe{diagram}
\crefname{diagram}{Diagram}{Diagrams}
\Crefname{diagram}{Diagram}{Diagrams}

\Crefname{prop}{Proposition}{Propositions}
\crefname{prop}{Proposition}{Propositions}
\Crefname{lem}{Lemma}{Lemmas}
\crefname{lem}{Lemma}{Lemmas}
\Crefname{cor}{Corollary}{Corollaries}
\crefname{cor}{Corollary}{Corollaries}

\Crefname{definition}{Definition}{Definitions}
\crefname{definition}{Definition}{Definitions}

\newtheorem*{theorem**}{Theorem\theoremnum}
\newenvironment{theorem*}[1][]{%
  \edef\theoremnum{\if\relax\detokenize{#1}\relax\else~#1\fi}%
  \begin{theorem**}
}{%
  \end{theorem**}
} 
\newtheorem*{conjecture**}{Conjecture\theoremnum}
\newenvironment{conjecture*}[1][]{%
  \edef\theoremnum{\if\relax\detokenize{#1}\relax\else~#1\fi}%
  \begin{conjecture**}
}{%
  \end{conjecture**}
} 
\newtheorem*{corollary**}{Corollary\theoremnum}
\newenvironment{corollary*}[1][]{%
  \edef\theoremnum{\if\relax\detokenize{#1}\relax\else~#1\fi}%
  \begin{corollary**}
}{%
  \end{corollary**}
} 

\theoremstyle{definition}
\newaliascnt{definition}{theorem}
\newtheorem{definition}[definition]{Definition}
\aliascntresetthe{definition}

\newaliascnt{proposition/definition}{theorem}
\newtheorem{proposition/definition}[proposition/definition]{Proposition/Definition}
\aliascntresetthe{proposition/definition}

\newaliascnt{conjecture}{theorem}

\aliascntresetthe{conjecture}

\newaliascnt{example}{theorem}
\newtheorem{example}[example]{Example}
\aliascntresetthe{example}

\newaliascnt{oproblem}{theorem}

\aliascntresetthe{oproblem}

\newaliascnt{remark}{theorem}
\newtheorem{remark}[remark]{Remark}
\aliascntresetthe{remark}

\newaliascnt{notation}{theorem}

\aliascntresetthe{notation}
\Crefname{notation}{Notation}{Notations}

\theoremstyle{remark}
\newtheorem*{note}{Note}

\makeatletter
\@ifundefined{Hy@theorem@refstepcounter}{}{%
  \def\hypthm@swap{%
    \let\hypthm@saved@refstepcounter\cref@old@refstepcounter
    \let\cref@old@refstepcounter\Hy@theorem@refstepcounter}%
  \def\hypthm@restore{\let\cref@old@refstepcounter\hypthm@saved@refstepcounter}%
  \def\hypthm@refstepcounter{%
    \@ifnextchar[\hypthm@refstepcounter@opt\hypthm@refstepcounter@noopt}%
  \def\hypthm@refstepcounter@opt[#1]#2{%
    \hypthm@swap\refstepcounter[#1]{#2}\hypthm@restore}%
  \def\hypthm@refstepcounter@noopt#1{%
    \hypthm@swap\refstepcounter{#1}\hypthm@restore}%
  \AtBeginDocument{%
    \ifdefined\cref@thmoptarg
      \patchcmd\cref@thmoptarg{\refstepcounter}{\hypthm@refstepcounter}{}{}%
      \patchcmd\cref@thmnoarg{\refstepcounter}{\hypthm@refstepcounter}{}{}%
    \fi}%
}
\makeatother

\begin{document}
\title[Monomial maps and $\Ascr$-equivalence]{A characterization of monomial maps under $\Ascr$-equivalence}
\author{R. Gim\'enez Conejero}
\address{Universidad Politécnica de Madrid, Escuela Técnica Superior de Ingeniería y Diseño Industrial (ETSIDI), Ronda de Valencia 3,
28012 Madrid, Spain}
\email{Roberto.Gimenez@uv.es}
\author{D. Gonzalez-Sanchez}
\address{Université Paris Cité and Sorbonne Université, CNRS, IMJ-PRG, F-75013 Paris, France}
\email{gonzalezsanchez@imj-prg.fr}

\begin{abstract}
We prove that two monomial maps from $\CC^n$ to $\CC^p$ are equal after a change of coordinates in source and target if, and only if, their semigroups of values agree up to a coordinate permutation. This completes the classification of $\Ascr$-finite monomial map germs in all dimensions. We also show that the semigroups defined by other well-known valuations are not invariant under change of coordinates.
\end{abstract}
\maketitle

\section{Introduction}

Classifying holomorphic map germs $f\colon(\CC^n,0)\to(\CC^p,0)$ up to $\Ascr$-equivalence, that is, up to biholomorphic changes of coordinates in the source and the target, is one of the central problems of singularity theory. Classifications usually produce lists of normal forms, and a recurring difficulty is to decide whether two normal forms in a list are really inequivalent: this requires invariants that are fine enough to separate them and computable in practice.

In this work we study map germs $f\colon(\CC^n,0)\to(\CC^p,0)$ whose coordinate functions are monomials, such as the cross-cap $(x,y^2,xy)$ and the cuspidal edge $(x,y^2,y^3)$, and we solve this problem for them: we attach to each such germ a purely combinatorial object, its \emph{semigroup of values}, which, up to a permutation of the variables, is a complete $\Ascr$-invariant (see \cref{thm:main}). Monomial maps are the basic link between singularity theory and toric geometry. If $A\subseteq\N^n$ is the set of exponents of the nonzero coordinates of $f$, the Zariski closure of the image of $f$ is the affine toric variety associated with $A$, whose torus has character lattice $\ZZ A$ \cite[Definition 1.1.7 and Proposition 1.1.8]{CoxLittleSchenck2011} and whose coordinate ring is the semigroup algebra $\CC[\N A]$ of the semigroup $\N A$ generated by the exponents \cite[Proposition 1.1.14]{CoxLittleSchenck2011}. Conversely, every affine toric variety with a torus-fixed point, normal or not, arises in this way \cite[Theorem 1.1.17]{CoxLittleSchenck2011} 
.
 Thus the image of $f$ is governed by the semigroup $\N A$, which is the \emph{semigroup of values} $\Gamma_f$ of $f$ studied in this paper (see \cref{def:semigroup}). Our results, however, apply to arbitrary monomial map germs, with no finiteness assumption.

Since every monomial map is weighted homogeneous for any choice of  weights, its local behaviour at the origin determines its global behaviour. Hence we work with germs at the origin, as is customary in singularity theory.

\begin{definition}
Let $n,p\in \N$. A \emph{monomial map germ} is a germ of a map $f:(\CC^n,0)\to(\CC^p,0)$ of the form $\xbm=(x_1,\ldots,x_n)\mapsto (m_i(\xbm))_{i\in[p]}$ where, for every $i\in [p]$, we have that 
\[m_i(\xbm) = b^{(i)}x_1^{a^{(i)}_1}\cdots x_n^{a^{(i)}_n}\]
for some $b^{(i)}\in \CC$ and $a^{(i)}_j\in \N$. %
\end{definition}

\begin{definition}
    Two holomorphic map germs $f,g\colon(\CC^n,0)\to(\CC^p,0)$ are \emph{$\Ascr$-equivalent} if
\[
g=\psi\circ f\circ\phi
\]
for biholomorphic germs $\phi$ and $\psi$ of the source and target. If $\phi$ (resp. $\psi$) is the identity, they are \emph{$\Lscr$-equivalent} (resp. $\Rscr$-equivalent). 
\end{definition}

We write $\Ocal_n$ for  the local ring of complex analytic functions in $n$ variables (sometimes written as $\CC\{x_1,\ldots,x_n\}$), and $f^*\Ocal_p\subseteq\Ocal_n$ is the pull-back algebra given by precomposition by $f$. It is clear that $\Rscr$-equivalences act on the pull-back algebra by precomposition, but $\Lscr$-equivalences leave it unchanged. More precisely,
\begin{equation}\label{eq:relative}
f\sim_\Ascr g
\quad\Longleftrightarrow\quad
\phi^*(f^*\Ocal_p)=g^*\Ocal_p
\end{equation}
for some $\Rscr$-equivalence $\phi$, see \cite[Theorem 2.7(iii)]{Wall1981}.

It was stated in Gaffney's Ph.D. thesis \cite[Section 5.20]{GaffneyThesis} and later cited in Wall's work \cite[Theorem 2.7]{Wall1981} that, under certain hypotheses ($\Ascr$-finiteness, see \cite[Chapter 6]{Mond2020}), two map germs $f,g:(\CC^n,0)\to(\CC^p,0)$, $n<p$, are $\Ascr$-equivalent if, and only if, the pull-back algebras $f^*\Ocal_p$ and $g^*\Ocal_p$ are isomorphic as algebras (the result also holds in the $\Ccal^\infty$ category).
By uniqueness of normalization, the same conclusion holds for finite, generically one-to-one germs (see \cref{rem:normalization}). Without such hypotheses, however, the statement fails, as the following simple example shows.

\begin{example}\label{ex:stuped:D}
    The monomial maps $f(x,y)=(x^2,y,0)$ and $g(x,y)=(x,y,0)$ have isomorphic algebras, but they are not $\Ascr$-equivalent (e.g., the differential ranks are not the same).
\end{example}

For a monomial germ $f$, we define in \cref{def:semigroup} a new object that encodes the pull-back algebra $f^*\Ocal_p\subseteq\Ocal_n$ combinatorially (see \cref{lem:pullback}), a monoid that we call the \textit{semigroup of values} $\Gamma_f$, and prove a general version of the statement above. We remark that it classifies these germs without any assumption of finiteness or finite determinacy (neither for $\Ascr$ nor for $\Kscr$, the contact equivalence; see \cite[Chapter 4]{Mond2020}).

\begin{theorem}\label{thm:main}
Let $f,g\colon(\CC^n,0)\to(\CC^p,0)$ be monomial germs. Then
\[
f\sim_\Ascr g
\quad\Longleftrightarrow\quad
\Gamma_g=\sigma_*\Gamma_f\text{ for some }\sigma\in S_n,
\]
where $\sigma_*$ permutes exponent coordinates. If this equality holds, then
\[
g=\psi\circ f\circ\phi_\sigma,
\qquad \phi_\sigma(\xbm)=(x_{\sigma(1)},\ldots,x_{\sigma(n)}),
\]
for a polynomial automorphism $\psi$ of $\CC^p$ fixing the origin.
\end{theorem}

For instance, $(x^4,y^6,xy^4)$ and $(x^4,y^6,x^2y^3)$ have coordinates of the same degrees and local algebras of the same dimension, but the only elements of degree $5$ of their semigroups of values are $(1,4)$ and $(2,3)$, respectively, so they are not $\Ascr$-equivalent (in fact, not even $\Kscr$-equivalent). In the other direction, the cuspidal edge $(x,y^2,y^3)$ and $(x,y^2,0)$ are $\Kscr$-equivalent but not $\Ascr$-equivalent (see \cref{ex:normal}).

Notice that \cref{thm:main} is an embedded statement: when $n<p$, it concerns the position of the image of $f$, which is a toric variety, inside $\CC^p$, rather than its abstract isomorphism class. The abstract problem was solved by Gonz\'alez P\'erez and Gonzalez-Sprinberg, who proved that the algebroid germ of a possibly non-normal affine toric variety at its zero-dimensional orbit determines its semigroup up to abstract isomorphism \cite[Corollary 3.3]{GPGS2004}. In \cref{sec:abstract} we deduce from their result that, for arbitrary monomial germs,
\[
f^*\Ocal_p\cong g^*\Ocal_p\quad\Longleftrightarrow\quad\Gamma_f\cong\Gamma_g
\]
as $\CC$-algebras and monoids, respectively (see \cref{prop:abstract}). Hence the abstract pull-back algebra recovers $\Gamma_f$ as an abstract monoid, but not its position in $\N^n$, which is what \cref{thm:main} detects. For instance, the germs of \cref{ex:stuped:D} have isomorphic semigroups of values, but they are not $\Ascr$-equivalent. Both points of view agree for finite, generically one-to-one monomial germs, a class that contains the $\Ascr$-finite ones when $n<p$: for them, $\Ascr$-equivalence, isomorphism of pull-back algebras and isomorphism of semigroups of values are equivalent (\cref{cor:finite}). This recovers, for monomial germs, the result of Gaffney recalled above. %

Finally, motivated by the setting of toric geometry, Rodrigues Hernandes and Ruas gave a general form for all $\Ascr$-finite monomial germs in the range $p\geq2n$, by means of an operation called the \textit{join}, in \cite[Theorem 4.4]{HernandesRuas2023}, following their classification of monomial surfaces in $4$-space \cite{HernandesRuas2019}. They also raised the question for $n<p<2n$ \cite[Remark 4.8]{HernandesRuas2023}, which was recently solved by Rodrigues Hernandes and the first-named author in \cite{GimenezConejero2026arxiv}, as well as the case $n\geq p$, closing all possible dimensions. 
However, these results do not decide when two of the normal forms they describe are $\Ascr$-equivalent. For instance, the general form in \cite[Theorem 4.4]{HernandesRuas2023} contains an arbitrary monomial, and different choices of the data may give $\Ascr$-equivalent germs. \Cref{thm:main}, together with \cite{HernandesRuas2023,GimenezConejero2026arxiv}, completes the classification of $\Ascr$-finite monomial map germs in all dimensions.

We also obtain the analogue of \cref{thm:main} for contact equivalence: two monomial germs are $\Kscr$-equivalent if, and only if, their ideals agree up to a permutation of the variables (\cref{rem:contact}). Moreover, \cref{thm:main} also holds for real germs, under real analytic and under smooth $\Ascr$-equivalence (\cref{rem:categories}). Finally, the semigroup of values does not extend in an obvious way to arbitrary germs: the semigroups defined by Gr\"obner and Okounkov valuations are not invariant under changes of coordinates, even for $\Ascr$-finite germs (\cref{sec:valuations}).

\subsection*{Structure of the paper}
In \cref{sec:semigroup} we introduce the semigroup of values and discuss other valuations. \Cref{sec:monomial} relates monomial germs to their pull-back algebras and introduces minimal forms. \Cref{sec:proof} contains the proof of \cref{thm:main} and its consequences, including contact equivalence and real germs. Finally, \cref{sec:abstract} compares \cref{thm:main} with results on abstract pull-back algebras, in particular with the theorem of Gaffney and Wall.

\subsection*{Notation}
We use:
\begin{itemize}
    \item $\xbm=(x_1,\ldots,x_n)$, $\abm\in\N^n$, $\xbm^{\abm}=\prod_i x_i^{a_i}$ and $|\abm|=\sum_i a_i$.
    \item The vectors $\ebm_i$ are the standard basis of $\ZZ^n$.
    \item A permutation $\sigma$ of the variables $x_i$ induces a map $\sigma_*$ on semigroups $\Gamma\subseteq\N^n$ and also an isomorphism $\phi_\sigma:(\CC^n,0)\to(\CC^n,0)$. In particular, $\xbm^{\abm}\circ\phi_\sigma=\xbm^{\sigma_*\abm}$.
\end{itemize}

\noindent \textbf{Methodology/AI disclosure.} The motivation to prove Theorem \ref{thm:main} and proof strategy is due to the authors. AI was used to simplify the original argument they had as follows: The AI suggested the use of the auxiliary subalgebras $ \Ocal_n^\Gamma$ and $\CC[\Gamma]$,  and gave the terminology of \textit{monomial matrices} used in \cref{prop:linear} (by contrast to lengthier explicit formulas by the authors). It also suggested the argument using maximal torus invariance, which gave a more conceptual proof than the one the authors had envisioned (which was inductive in the total degrees of the monomials). Finally, AI suggested  \cref{cor:subalgebras,cor:finite}, which we decided to include in the manuscript. In addition, we used AI for general typesetting corrections.

\section{The semigroup of values}\label{sec:semigroup}%

We define the semigroup associated to a monomial map.

\begin{definition}\label{def:semigroup}
Let $n\ge 1$ and let $\mathbf{v}$ be the map \[
\begin{aligned}
    \mathbf{v}:\{\text{monomials in }n\text{ variables}\}&\to \N^n\\
    m(\xbm)=bx_1^{a_1}\cdots x_n^{a_n}&\mapsto (a_1,\ldots,a_n)
\end{aligned}\]
where we assume that $\mathbf{v}(0):=0^n$. Then, the \textit{semigroup of values} of a monomial map germ $f$ given by monomials $m_i(\xbm)$ for $i\in[p]$ is 
\[\Gamma_f\coloneqq \big\langle  \mathbf{v}\big(m_i(\xbm)\big) \big\rangle_{i\in[p]}\cup\{0^n\}\] 
as a subsemigroup of $\N^n$.
\end{definition}

\begin{remark}
    This is a multi-variable generalization of the semigroup of a plane curve singularity $(C,0)\subset(\CC^2,0)$, see, e.g., \cite{Wall2004,FernandezHernandez2023}:
    \[\Gamma_C\coloneqq\big\{ \ord (\eta\co\gamma):\eta\in\CC\{x,y\},\ \eta\co\gamma\neq0\big\},\]
    where $\gamma:(C,0)\to(\CC^2,0)$ is an injective parametrization of $(C,0)$. Indeed, for monomial parametrizations $\gamma(t)=(t^a,t^b)$, it is easy to see that
    \[\Gamma_C=\Gamma_\gamma.\]
\end{remark}

\begin{note}
    Observe that the semigroup of values $\Gamma_f$ is actually a monoid. We keep the term semigroup for consistency with the curve case mentioned above.
\end{note}

\subsection{Valuations}\label{sec:valuations}%
Now we discuss the following statement: \textit{the semigroup of values $\Gamma_f$ is a coarser invariant than the pull-back algebra $f^*\Ocal_p$}.

First, one would need to extend our notion of valuation $\mathbf{v}$ described in \cref{def:semigroup} to a valuation
\[\mathbf{v}^{ext}:\Ocal_n\to\Nbb^n.\]
And then we simply define $\Gamma_f^{ext}\coloneqq \mathbf{v}^{ext} \big(f^*\Ocal_p\big)$. We will see that there is no clear sensible way of doing this.

A classical choice is the \textit{Gröbner valuation} (cf. \cite[pp.~950--951]{Kaveh2012}), which consists in choosing a monomial ordering $\prec$ in $\Ocal_n$, such as the degree lexicographic order, and then defining%
\[\mathbf{v}^{\text{Gröb}}\big(\rho(\xbm)\big)\coloneqq\mathbf{v}\left(\min_\prec\big\{\text{monomials in the series expansion of }\rho(\xbm)\big\}\right).\]
Under this definition, we would set
\[\Gamma_f^{\text{Gröb}}\coloneqq \mathbf{v}^{\text{Gröb}}\big(f^*\Ocal_p\big),\]
which recovers our definition of semigroup of values for monomial maps successfully. However, the following example shows that there are isomorphic algebras $f^*\Ocal_p\cong g^*\Ocal_p$ with different semigroups of values $\Gamma_f^{\text{Gröb}}\neq\Gamma_g^{\text{Gröb}}$.

\begin{example}
    Consider the germ $H_k$ in Mond's classification \cite{Mond1985}:
    \[\begin{aligned}
        f:(\CC^2,0)&\to(\CC^3,0)\\
        (x,y)&\mapsto (x,y^3,xy+y^{3k-1})
    \end{aligned}\]
    for $k\geq2$, and also
    \[\begin{aligned}
        \phi:(\CC^2,0)&\to(\CC^2,0)\\
        (x,y)&\mapsto (x,y+x)
    \end{aligned}\]
Then, if we define $g$ as $f\co\phi$, both germs are obviously $\Ascr$-equivalent and, in particular, $\phi$ also provides the isomorphism between pull-back algebras $f^*\Ocal_3\cong g^*\Ocal_3$. 

However, 
\[\mathbf{v}(y^3)=\mathbf{v}^{\text{Gröb}}(y^3)=(0,3)\in\Gamma_f^{\text{Gröb}},\]
while
\[(0,3)\notin\Gamma_g^{\text{Gröb}}.\]
One can see this since any element in $g^*\Ocal_3$ that contains the monomial $y^3$ as a term, also contains the term $xy^2$, and $xy^2\prec y^3$.
\end{example}

Another extension of the valuation $\mathbf{v}$ could be the \textit{Okounkov valuation} (cf. \cite[Section 2]{Okounkov1996} and \cite[Section 1.1]{Lazarsfeld2009}). We define it now in general.

Let
\[
(\CC^n,0)=Y_0\supset Y_1\supset\cdots\supset Y_n=\{0\}
\]
be a complete flag of germs of smooth subvarieties with $\codim Y_i=i$, and let $s_i$ be a local equation of $Y_i$ in $Y_{i-1}$. For a nonzero function $\eta\in\Ocal_n$, we define
\[
\mathbf{v}^{\text{Oko}}(\eta)=\bigl(\mathbf{v}_1(\eta),\ldots,\mathbf{v}_n(\eta)\bigr)\in\Nbb^n
\]
recursively as follows. Set $\eta_0=\eta$. Having defined a nonzero function $\eta_{i-1}$ on $Y_{i-1}$, let
\[
\mathbf{v}_i(\eta)=\operatorname{ord}_{Y_i}(\eta_{i-1})
\]
be its order of vanishing along $Y_i$, write $\eta_{i-1}=s_i^{\mathbf{v}_i(\eta)}\,\tilde\eta_i$ on $Y_{i-1}$, and let $\eta_i=\tilde\eta_i|_{Y_i}$, which is a nonzero function on $Y_i$.
We can recover the valuation $\mathbf{v}$ on monomials by choosing the flag induced by the coordinate variables. However, this raises two problems. Firstly, there is no canonical choice of flag subvarieties for non-monomial maps. Secondly, as the following example shows, the semigroup of values $\Gamma_f^{\text{Oko}}$ is not invariant under $\Ascr$-equivalence either, even for $\Ascr$-finite germs, so it is not invariant under isomorphisms of the pull-back algebras $f^*\Ocal_p$ either.

\begin{example}\label{ex:S1}
Consider the germ $S_1$ of Mond's classification \cite{Mond1985},
    \[\begin{aligned}
        f:(\CC^2,0)&\to(\CC^3,0)\\
        (x,y)&\mapsto (x,y^2,y^3+x^2y),
    \end{aligned}\]
which is $\Ascr$-finite, with $\Ascr_e$-codimension $1$ \cite[Example 3.5(3)]{Mond2020}, and
    \[\begin{aligned}
        \phi:(\CC^2,0)&\to(\CC^2,0)\\
        (x,y)&\mapsto (x,y+x).
    \end{aligned}\]
Then, if we define the germ $g$ as $f\co\phi$, both are $\Ascr$-equivalent, therefore $f^*\Ocal_3$ is isomorphic to $g^*\Ocal_3$.

Consider the coordinate flag $\CC^2\supset\{y=0\}\supset\{0\}$. For this flag, $\mathbf{v}^{\text{Oko}}(\eta)=(u,v)$, where $u$ is the largest integer such that $y^u$ divides $\eta$ and $v$ is the order of $(\eta/y^u)(x,0)$. Since $(y^3+x^2y)^2=y^2(y^2+x^2)^2$, every element of $f^*\Ocal_3$ can be written as
\[
A(x,y^2)+y(y^2+x^2)\,B(x,y^2)
\]
for convergent series $A$ and $B$. The first summand only contains even powers of $y$, so the values obtained from it are
\[\{(u,v)\in\N^2:u\text{ even}\}.\]
The second one has only odd powers, and the coefficient of the lowest power of $y$ is divisible by $x^2$. This shows that
\[
\Gamma_f^{\text{Oko}}=\{(u,v)\in\N^2:u\text{ even}\}\cup\{(u,v)\in\N^2:u\text{ odd},\ v\geq2\}.
\]
However, $(x+y)^2-x^2=y^2+2xy$ belongs to $g^*\Ocal_3$, so
\[
\mathbf{v}^{\text{Oko}}(y^2+2xy)=(1,1)\in\Gamma_g^{\text{Oko}},
\]
while $(1,1)$ lies neither in $\Gamma_f^{\text{Oko}}$ nor in its image under the transposition of the coordinates. Hence, even for $\Ascr$-finite germs, the semigroup of values of a fixed Okounkov valuation is not an $\Ascr$-invariant, and it need not be $\N^n$.
\end{example}

Note that $\Ascr$-finite germs with $n<p$ are finite and generically one-to-one (indeed, they are $\Kscr$-finite, hence finite, see \cite[Appendix D]{Mond2020} and compare with \cref{rem:normalization}).

 For monomial germs of this kind, \cref{cor:finite} shows that even the abstract pull-back algebra determines the $\Ascr$-class.

\section{Monomial germs and their pull-back algebras}\label{sec:monomial}

Throughout this section, a monomial germ is a map $f:\CC^n\to\CC^p$ of the form
\[
f=(b_1\xbm^{\abm^{(1)}},\ldots,b_p\xbm^{\abm^{(p)}}),
\qquad b_i\in\CC,
\]
where $\abm^{(i)}\in\N^n\setminus\{0\}$ whenever $b_i\ne0$. Note that any monomial germ is $\Ascr$-equivalent (in fact $\Lscr$-equivalent) to the monomial germ obtained by replacing every nonzero $b_i$ by 1. If this is the case, we say that $f$ is \emph{normalized}.

For a submonoid $\Gamma\subseteq\N^n$, we introduce now two auxiliary subalgebras that will simplify our arguments:
\begin{equation}\label{eq:aux}
\Ocal_n^\Gamma=\{h\in\Ocal_n:\supp(h)\subseteq\Gamma\}
\quad \text{and}\quad 
\CC[\Gamma]=\bigoplus_{\abm\in\Gamma}\CC \xbm^{\abm}\subseteq\CC[\xbm],
\end{equation}
where the support of an analytic function $h=\sum_{\abm\in\N^n}c_{\abm}\xbm^{\abm}\in\Ocal_n$ is the subset of $\N^n$ such that the corresponding partial derivative is nonzero at zero, that is,
\[
\supp(h)=\Big\{\abm\in\N^n:\frac{\partial^{|\abm|}h}{\partial \xbm^{\abm}}(0)\neq0\Big\}=\big\{\abm\in\N^n:c_{\abm}\neq0\big\}.
\]
Observe that $\Ocal_n^\Gamma$ contains analytic functions while $\CC[\Gamma]$ only contains polynomials. 

\begin{lemma}\label{lem:pullback}
For every monomial germ $f$, one has $f^*\Ocal_p=\Ocal_n^{\Gamma_f}$.
\end{lemma}
\begin{proof}
Without loss of generality, we can assume that the nonzero coordinates are normalized and $f$ is not identically zero. 

It is trivial to see that $f^*\Ocal_p\subseteq\Ocal_n^{\Gamma_f}$. 

For the reverse inclusion, we show that if $h=\sum_{\abm\in\Gamma_f}c_{\abm}\xbm^{\abm}$ is a convergent power series in $\Ocal_n^{\Gamma_f}$, then it is equal to $H\circ f$ for some convergent power series $H$. Assume that $\abm^{(1)},\ldots,\abm^{(s)}$ are the nonzero exponents of the monomial map $f$. For each $\abm\in\Gamma_f$, we denote by $\kbm(\abm)\in\N^s$ an $s$-tuple such that $\abm=\sum_i k_i(\abm) \abm^{(i)}$. Hence, since $h=H\circ f$ for
\[
H(\Xbm)=\sum_{\abm\in\Gamma_f}c_{\abm}\Xbm^{\kbm(\abm)},
\]
 it is enough to show that $H$ is convergent.   Notice that, if  $D\coloneqq \max_i|\abm^{(i)}|$, we have that $|\abm|\leq D|\kbm(\abm)|$ for any $\abm$. Therefore, convergence of $H$ is a straightforward consequence of the convergence of $h$ and the Cauchy--Hadamard Theorem in several variables. 
\end{proof}

For any finitely generated submonoid $\Gamma$ of $\mathbb{N}^n$, there exists a \textit{unique} minimal set of generators with respect to inclusion (see, e.g., \cite[Chapter 3, Exercise 6]{RosalesGarciaSanchez1999} or \cite[p. 59]{Bruns2001}). This subset is called the \emph{Hilbert basis} of $\Gamma$ and can be computed, see \cite{Bruns2001}. %

\begin{proposition}\label{prop:minimal}
Let $\{\abm^{(i)}\}_{i\in I}$ for some $I\subset [p]$ be the Hilbert basis of $\Gamma_f$. Then, $f$ is $\Lscr$-equivalent to
\begin{equation}\label{eq:minimal}
\big((\xbm^{\abm^{(i)}})_{i\in I},0,\ldots,0\big).
\end{equation}
\end{proposition}
\begin{proof} We can assume that we have normalized the coefficients of $f$  and that we have reordered the coordinates so that the first $r=|I|$ form the Hilbert basis of $\Gamma_f$. Every remaining nonzero coordinate is thus a monomial $P_j(\xbm^{\abm^{(1)}},\dots,\xbm^{\abm^{(r)}})$ in these first $r$ coordinates. The triangular automorphism
\[
\begin{aligned}
(X_1,\ldots,X_p)\longmapsto
\bigl(X_1,\ldots,X_r,&X_{r+1}-P_{r+1}(X_1,\dots,X_r),\\
&\ldots,X_p-P_p(X_1,\dots,X_r)\bigr)
\end{aligned}
\]
removes them (we may set $P_j=0$ when the corresponding coordinate is zero). This clearly defines an $\Lscr$-equivalence and the result follows.
\end{proof}

\begin{definition}[Minimal form]
A monomial germ $f$ in the form of \cref{eq:minimal}, where $\{\abm^{(i)}\}_{i\in I}=\{\abm^{(1)},\dots,\abm^{(r)}\}$ is a Hilbert basis of $\Gamma_f$, is said to be in a \emph{minimal form}.
\end{definition}

\begin{lemma}\label{eq:if}
 As a minimal form is unique up to permutation of its nonzero coordinates, for any permutation $\sigma$ of the variables, if $\Gamma_g=\sigma_*\Gamma_f$ for two monomial maps $f$ and $g$, reducing $f\circ\phi_\sigma$ and $g$ to the same ordered minimal form gives
\begin{equation}
g=\psi\circ f\circ\phi_\sigma
\end{equation}
with $\psi$ a polynomial automorphism fixing $0$.
\end{lemma}
\begin{proof}
Minimal forms of $g$ and $f\circ\phi_\sigma$ are, respectively, $\psi_g\circ g$ and $\psi_f\co f\circ\phi_\sigma$ for some polynomial isomorphisms $\psi_g,\psi_f$ by \cref{prop:minimal}, and they are equal after a permutation $\Sigma$ of the monomial coordinates. Then, letting $\psi=\psi_g^{-1}\co\psi_\Sigma\co \psi_f$ the result follows, for the isomorphism $\psi_\Sigma$ induced by $\Sigma$. 
\end{proof}

\section{Initial algebras and the proof of the main theorem}\label{sec:proof}

To prove our main result, it suffices to work with an algebra associated with $f^*\Ocal_p$, namely, its \emph{initial algebra}, which is a graded subalgebra of $\CC[\xbm]$ (recall that the pull-back algebra is a subalgebra of $\Ocal_n$). 

\begin{definition}[Initial algebra]\label{def:initial-algebra}
Let $A\subset \Ocal_n$ be a subalgebra. For an element $h\in \Ocal_n$, let $h_d$ be its homogeneous part of total degree $d$. Then we define
\[
\In(A)\coloneqq \bigoplus_{d\geq0} \{h_d:h\in A\cap\mfrak_n^d\}
\]
where $\mfrak_n$ is the maximal ideal of $\Ocal_n$.
\end{definition}

The following example already illustrates its relation with the semigroup of values (or, rather, with $\CC[\Gamma]$, recall \cref{eq:aux}). This is formalized in \cref{lem:initial-part-for-monomial-germs} below.

\begin{example}\label{ex:initial-algebra}
Let $n=1$ and let $C$ be the plane branch parametrized by $\gamma(t)=(t^4,t^6+t^7)$, so that $A=\gamma^*\Ocal_2=\CC\{t^4,t^6+t^7\}\subset\Ocal_1$. For $h\in\Ocal_1$, the homogeneous part $h_d$ is a multiple of $t^d$, and it is nonzero for $h\in A\cap\mfrak_1^d$ exactly when $\ord h=d$. Hence
\[
\In(A)=\bigoplus_{d\in\Gamma_C}\CC\, t^d=\CC[\Gamma_C],
\]
where $\Gamma_C$ is the semigroup of the branch recalled after \cref{def:semigroup}. In this case $\Gamma_C=\langle 4,6,13\rangle$ (see, e.g., \cite{Wall2004}), where the generator $13$ comes from
\[
(t^6+t^7)^2-(t^4)^3=2t^{13}+t^{14}\in A.
\]
In particular, $t^{13}\in\In(A)$ but $t^{13}\notin\CC[t^4,t^6]$. Thus $\In(A)$ is, in general, strictly larger than the algebra generated by the initial forms of the coordinate functions of the germ.
\end{example}

\begin{lemma}\label{lem:initial-part-for-monomial-germs}
Let $f$ be a monomial germ. Then, $\In(f^*\Ocal_p)=\CC[\Gamma_f]$.
\end{lemma}

\begin{proof}
We have that  $\In(f^*\Ocal_p)\supset\CC[\Gamma_f]$ as any element of the form $\xbm^{\abm}$ for $\abm\in \Gamma_f$ is clearly in $\In(f^*\Ocal_p)$.

Conversely, given any $h\in \In(f^*\Ocal_p)$, we have that
\[
h = \sum_i (h^{(i)})_{d_i}
\]for  $h^{(i)}\in f^*\Ocal_p\cap \mfrak_n^{d_i}=\Ocal_n^{\Gamma_f}\cap \mfrak_n^{d_i}$, by \cref{lem:pullback}. In particular, the initial parts $(h^{(i)})_{d_i}$ are in $\Ocal_n^{\Gamma_f}$ for any $i$, so they are generated by monomials in $\CC[\Gamma_f]$.
\end{proof}

The initial algebras of $f^*\Ocal_p$ and $g^*\Ocal_p$, for two $\Ascr$-equivalent germs $f$ and $g$ (not necessarily monomial), can be related via the differential of the $\Rscr$-equivalence, as the next result shows.

\begin{proposition}\label{prop:initial-parts-and-A-eq}
Let $A\subset \Ocal_n$ be a subalgebra and $\phi:(\CC^n,0)\to(\CC^n,0)$ be a biholomorphism. Then, $\In(\phi^*A)=(D_0\phi)^*\In(A)$. In particular, if $f,g:(\CC^n,0)\to(\CC^p,0)$ are $\Ascr$-equivalent germs related via $g=\psi\co f\co \phi$, we have that
\begin{equation}\label{eq:initial-invariant}
\In(g^*\Ocal_p)=(D_0\phi)^*\In(f^*\Ocal_p).
\end{equation}
\end{proposition}

\begin{proof}
The automorphism $\phi^*$ preserves every $\mfrak_n^d$, and $(h\circ\phi)_d=h_d\circ D_0\phi$ for $h\in\mfrak_n^d$. This proves the equality $\In(\phi^*A)=(D_0\phi)^*\In(A)$ degree by degree. To prove \cref{eq:initial-invariant}, we have that \[\In(g^*\Ocal_p)=\In(\phi^*f^*\psi^*\Ocal_p)=\In(\phi^*f^*\Ocal_p) = (D_0\phi)^*\In(f^*\Ocal_p)\] where we have used that $\psi$ is a biholomorphism in the second equality and our previous result in the third.
\end{proof}

\cref{prop:initial-parts-and-A-eq} has a particularly useful consequence when dealing with monomial germs.

\begin{corollary}\label{cor:A-eq-monomial-germs-algebra-equality}
Let $f,g\colon(\CC^n,0)\to(\CC^p,0)$ be monomial germs with $g=\psi\circ f\circ\phi$ for biholomorphisms $\psi$ of the target and $\phi$ of the source. Then,
\[
\CC[\Gamma_g] = (D_0\phi)^*\CC[\Gamma_f].
\]
\end{corollary}

\begin{proof}
Since $g=\psi\co f\co\phi$, \cref{prop:initial-parts-and-A-eq} gives
\[
\In(g^*\Ocal_p)=(D_0\phi)^*\In(f^*\Ocal_p).
\]
 On the other hand, $f$ and $g$ are monomial germs, so \cref{lem:initial-part-for-monomial-germs} applied to each of them yields
\[
\In(f^*\Ocal_p)=\CC[\Gamma_f]
\quad\text{and}\quad
\In(g^*\Ocal_p)=\CC[\Gamma_g].
\]
Substituting these two equalities into the previous one, we obtain
\[
\CC[\Gamma_g]=\In(g^*\Ocal_p)=(D_0\phi)^*\In(f^*\Ocal_p)=(D_0\phi)^*\CC[\Gamma_f].\qedhere
\]
\end{proof}

The last ingredient that we need shows that we may replace the linear transformation $D_0\phi$ by a \emph{monomial matrix}. Recall that a \emph{monomial matrix} is, by definition, a product of a diagonal invertible matrix and a permutation matrix. %

\begin{proposition}\label{prop:linear}
Let $V,W\subseteq\CC[\xbm]$ be vector subspaces spanned by monomials. If $\ell^*V=W$ for some $\ell\in\GL_n(\CC)$, then $\mu^*V=W$ for a monomial matrix $\mu$. In particular, if $\ell^*\CC[\Gamma]=\CC[\Gamma']$, then $\Gamma'=\sigma_*\Gamma$ for a variable permutation $\sigma$.
\end{proposition}
\begin{proof}
Let $T=\{\operatorname{diag}(t_1,\ldots,t_n):t_i\in\CC^*\}\cong(\CC^*)^n$ be the diagonal torus of $\GL_n(\CC)$, which acts on monomials by
\[
\operatorname{diag}(t_1,\ldots,t_n)^*\xbm^{\abm}=t_1^{a_1}\cdots t_n^{a_n}\xbm^{\abm},
\]
and consider the stabilizer
\[
\Stab (W)=\{M\in\GL_n(\CC):M^*W=W\}.
\]
For each $d$, the degree $d$ part $W_d$ is finite dimensional, and the condition $M^*W_d\subseteq W_d$ is Zariski closed in $\GL_n(\CC)$. Since $M^*$ is invertible on $\CC[\xbm]_d$, the inclusion is actually an equality. Intersecting these closed stabilizers over all $d$ shows that $\Stab (W)$ is a linear algebraic group, i.e., a Zariski-closed subgroup of $\GL_n(\CC)$. %

Both $T$ and $\ell^{-1}T\ell$ lie in $\Stab (W)$. Indeed, they preserve $W$ because $W$ and $V$, respectively, are spanned by monomials. They are connected and maximal tori of $\GL_n(\CC)$, hence maximal tori of $\Stab (W)^\circ$. By conjugacy of maximal tori \cite[\S21.3, Corollary A]{Humphreys1975}, there is $c\in \Stab (W)^\circ$ with
\[
c\ell^{-1}T\ell c^{-1}=T.
\]
Then, $\mu=\ell c^{-1}$ normalizes $T$ and satisfies
\[
\mu^*V=(c^{-1})^*\ell^*V=(c^{-1})^*W=W.
\]
The normalizer of the diagonal torus consists of monomial matrices, since its elements permute the common eigenspaces $\CC \ebm_i$ of $T$ (see, e.g., \cite[Example 1.2.1]{Conrad2014}). Finally, if the permutation of $\mu$ is $\sigma$, then $\mu^*\xbm^{\abm}$ is a nonzero multiple of $\xbm^{\sigma_*\abm}$. This proves the last assertion.
\end{proof}

\begin{proof}[Proof of \cref{thm:main}]
For any pair  $f\sim_\Ascr g$, by \cref{cor:A-eq-monomial-germs-algebra-equality}, we have that $ \CC[\Gamma_g]=(D_0\phi)^*\CC[\Gamma_f]$ and, by \cref{prop:linear}, the result follows. 

The converse, with the stated polynomial realization, is \cref{eq:if}.
\end{proof}

\begin{example}\label{ex:normal}
The minimal germs $(x^2,y^2,x^2y)$ and $(x^2,y^2,xy^2)$ are $\Ascr$-equivalent by exchanging $x$ and $y$ and then the first two target coordinates. Neither of them is $\Ascr$-equivalent to $(x^2,y^2,xy^3)$: its semigroup of values $\langle(2,0),(0,2),(1,3)\rangle$ has no element $\abm$ with $|\abm|=3$, whereas $(2,1)$ and $(1,2)$, respectively, belong to the semigroups of values of the other two.

Likewise, $(x^4,y^6,xy^4)$ and $(x^4,y^6,x^2y^3)$ are not $\Ascr$-equivalent, although their coordinates have the same degrees and both local algebras $\Ocal_2/I_f$, where $I_f$ is the ideal generated by the coordinates of $f$, have dimension $18$. Indeed, the number of standard monomials is $24-3\cdot2=18$ for the first ideal and $24-2\cdot3=18$ for the second. Their monomial ideals do not agree under either permutation of the variables, so they are not even $\Kscr$-equivalent, by \cref{rem:contact} below.

On the other hand, the semigroup of values detects more than the contact class. The cuspidal edge $(x,y^2,y^3)$ and the germ $(x,y^2,0)$ have the same coordinate ideal $(x,y^2)$, so they are $\Kscr$-equivalent by \cref{rem:contact}. However, their semigroups of values $\langle(1,0),(0,2),(0,3)\rangle$ and $\langle(1,0),(0,2)\rangle$ are not related by a permutation of the coordinates, so they are not $\Ascr$-equivalent by \cref{thm:main}.
\end{example}

\begin{remark}[Real case]\label{rem:categories}
\Cref{thm:main} also holds for real monomial germs $(\RR^n,0)\to(\RR^p,0)$ under real analytic and under smooth $\Ascr$-equivalence. 

The converse implication only uses coordinate permutations and the polynomial automorphisms of \cref{prop:minimal}, which are defined over $\RR$. 

For the direct implication, let $g=\psi\circ f\circ\phi$. Taking Taylor series, the same identity holds for formal power series, where $\phi$ and $\psi$ become formal automorphisms with the same linear parts. The proofs of \cref{lem:pullback,lem:initial-part-for-monomial-germs,prop:initial-parts-and-A-eq} hold verbatim in $\RR[[\xbm]]$ (the formal version of \cref{lem:pullback} needs no convergence estimate), so $\RR[\Gamma_g]=(D_0\phi)^*\RR[\Gamma_f]$. Extending scalars to $\CC$, \cref{prop:linear} gives $\Gamma_g=\sigma_*\Gamma_f$. 

Note, however, that \cref{lem:pullback} holds for $\RR[[\xbm]]$ but fails if $\Ocal_n$ is replaced by the algebra $\mathcal E_n$ of smooth germs. For $f(x)=x^2$, consider the smooth germ
\[
h(x)=\begin{cases} e^{-1/x^2}, & x>0,\\ 0, & x\le 0.\end{cases}
\]
All its derivatives vanish at $0$, so its Taylor support is empty and, in particular, contained in $\Gamma_f$. However, $h\notin f^*\mathcal E_1$: every function of the form $H(x^2)$ is even, whereas $h$ is not.
\end{remark}

\begin{corollary}\label{cor:normal}
Two minimal monomial germs are $\Ascr$-equivalent if and only if they agree after permutations of source and target coordinates. Thus $f\mapsto\Gamma_f$ induces a bijection between $\Ascr$-classes of monomial germs $(\CC^n,0)\to(\CC^p,0)$ and $S_n$-orbits of finitely generated submonoids of $\N^n$ with at most $p$ indecomposable elements.
\end{corollary}
\begin{proof}
Apply \cref{thm:main} and uniqueness of the minimal generating set. Every monoid with at most $p$ generators is realized by \eqref{eq:minimal} (see also the beginning of \cref{cor:subalgebras}).
\end{proof}

In particular, any two $\Ascr$-equivalent monomial germs are related by global polynomial automorphisms fixing $0$. However, $\Ascr$-equivalences need not be polynomial in general, as the following example shows.

\begin{example}[Nonlinear self-equivalences]\label{ex:self}
For $f=(x^2,y^2,x^2y)$, put
\[
\phi(x,y)=(x,y(1+x^2)),\qquad
\psi(X,Y,Z)=\bigl(X,Y(1+X)^{-2},Z(1+X)^{-1}\bigr).
\]
Then $\psi\circ f\circ\phi=f$. Nevertheless, every source change occurring in a self-equivalence of this $f$ has diagonal linear part. By \eqref{eq:initial-invariant}, that linear part preserves the degree-$2$ span $\langle x^2,y^2\rangle$, which forces it to be monomial, and the degree-$3$ line $\CC x^2y$, which excludes the transposition.
\end{example}

\begin{remark}[Contact equivalence]\label{rem:contact}
Two germs are $\Kscr$-equivalent if and only if a source biholomorphism $\phi$ carries the ideal generated by the coordinates of one onto the ideal generated by the coordinates of the other; see \cite[Section 4.4]{Mond2020}. For an ideal $I\subseteq\Ocal_n$, define its initial ideal $\In(I)\subseteq\CC[\xbm]$ as in \cref{def:initial-algebra}. Hence, the proof of \cref{prop:initial-parts-and-A-eq} gives that $\In(\phi^*I)=(D_0\phi)^*\In(I)$. Let $I=\big(\xbm^{\abm^{(1)}},\ldots,\xbm^{\abm^{(s)}}\big)\Ocal_n$ be a monomial ideal, and let
\[
\Lambda_I=\bigcup_{i=1}^{s}\big(\abm^{(i)}+\N^n\big)\subseteq\N^n
\]
be the set of exponents of the monomials in $I$. A power series lies in $I$ if and only if all its terms do, that is, $h\in I$ if and only if $\supp(h)\subseteq\Lambda_I$. Consequently,
\[
\In(I)=\bigoplus_{\bbm\in\Lambda_I}\CC\,\xbm^{\bbm}=\big(\xbm^{\abm^{(1)}},\ldots,\xbm^{\abm^{(s)}}\big)\CC[\xbm],
\]
so the initial ideal of a monomial ideal is spanned by the same monomials.
Therefore, \cref{prop:linear}, together with the last sentence of its proof, shows that two monomial germs are $\Kscr$-equivalent if, and only if, their monomial ideals agree up to a coordinate permutation.
\end{remark}

We finish this section with a corollary on arbitrary submonoids.

\begin{corollary}\label{cor:subalgebras}
For arbitrary submonoids $\Gamma,\Gamma'\subseteq\N^n$, the following are equivalent:
\begin{enumerate}[(i)]
\item $\phi^*\Ocal_n^\Gamma=\Ocal_n^{\Gamma'}$ for some source biholomorphism $\phi$;
\item $\ell^*\CC[\Gamma]=\CC[\Gamma']$ for some $\ell\in\GL_n(\CC)$;
\item $\Gamma'=\sigma_*\Gamma$ for some $\sigma\in S_n$.
\end{enumerate}
\end{corollary}
\begin{proof}
We show first when these submonoids are realized as semigroups of values and how to argue with map germs from there. If $\Gamma\neq\{0\}$ is finitely generated, let $\abm^{(1)},\ldots,\abm^{(r)}$ be its Hilbert basis and consider the monomial germ
\[
f_\Gamma=\big(\xbm^{\abm^{(1)}},\ldots,\xbm^{\abm^{(r)}}\big)\colon(\CC^n,0)\to(\CC^r,0).
\]
By construction $\Gamma_{f_\Gamma}=\Gamma$, so $\Ocal_n^\Gamma=f_\Gamma^*\Ocal_r$ by \cref{lem:pullback}, and $\In(\Ocal_n^\Gamma)=\CC[\Gamma]$ by \cref{lem:initial-part-for-monomial-germs}. If $\Gamma'$ is also finitely generated and nonzero, we may add zero coordinates so that $f_\Gamma$ and $f_{\Gamma'}$ have the same target, which changes neither the pull-back algebras nor the semigroups of values. Then, by \cref{eq:relative}, condition (i) means precisely that $f_\Gamma\sim_\Ascr f_{\Gamma'}$, and the equivalence of (i) and (iii) is \cref{thm:main} applied to $f_\Gamma$ and $f_{\Gamma'}$.

If $\Gamma$ is not finitely generated, it is not the semigroup of values of any monomial germ, because $\Gamma_f$ is generated by the at most $p$ exponents of $f$. Nevertheless, the equality
\begin{equation}\label{eq:initial-OGamma}
\In(\Ocal_n^\Gamma)=\CC[\Gamma]
\end{equation}
holds for every submonoid $\Gamma\subseteq\N^n$, by the argument of \cref{lem:initial-part-for-monomial-germs}, without passing through a germ. Indeed, for any $h\in\Ocal_n^\Gamma\cap\mfrak_n^d$ we have $\supp(h_d)\subseteq\supp(h)\subseteq\Gamma$, so $h_d\in\CC[\Gamma]$. Conversely, if $\abm\in\Gamma$ and $|\abm|=d$, then $\xbm^{\abm}\in\Ocal_n^\Gamma\cap\mfrak_n^d$ is its own homogeneous part of degree $d$, so $\xbm^{\abm}\in\In(\Ocal_n^\Gamma)$. We now prove the equivalences for arbitrary $\Gamma$ and $\Gamma'$.

(i)$\Rightarrow$(ii). Let $\phi$ be a source biholomorphism with $\phi^*\Ocal_n^\Gamma=\Ocal_n^{\Gamma'}$. Applying \cref{prop:initial-parts-and-A-eq} to the subalgebra $A=\Ocal_n^\Gamma$, and \cref{eq:initial-OGamma} to $\Gamma$ and $\Gamma'$, we obtain
\[
\CC[\Gamma']=\In(\Ocal_n^{\Gamma'})=\In(\phi^*\Ocal_n^\Gamma)=(D_0\phi)^*\In(\Ocal_n^\Gamma)=(D_0\phi)^*\CC[\Gamma].
\]
Hence (ii) holds with $\ell=D_0\phi$, which is invertible because $\phi$ is a biholomorphism.

(ii)$\Rightarrow$(iii). The subspaces $\CC[\Gamma]$ and $\CC[\Gamma']$ are spanned by monomials, so \cref{prop:linear} can still be used and it gives $\Gamma'=\sigma_*\Gamma$ for some permutation $\sigma\in S_n$.

(iii)$\Rightarrow$(i). Take $\phi=\phi_\sigma$. Since $\xbm^{\abm}\circ\phi_\sigma=\xbm^{\sigma_*\abm}$, for $h=\sum_{\abm}c_{\abm}\xbm^{\abm}\in\Ocal_n$ we have $\phi_\sigma^*h=\sum_{\abm}c_{\abm}\xbm^{\sigma_*\abm}$, which is the convergent series obtained from $h$ by permuting the variables, and $\supp(\phi_\sigma^*h)=\sigma_*\supp(h)$. As $\sigma_*$ is a bijection of $\N^n$ and $\phi_\sigma^*$ is an automorphism of $\Ocal_n$, it follows that $\phi_\sigma^*\Ocal_n^\Gamma=\Ocal_n^{\sigma_*\Gamma}=\Ocal_n^{\Gamma'}$.
\end{proof}

\section{Abstract pull-back algebras}\label{sec:abstract}

\Cref{thm:main} classifies monomial germs by the position of their semigroups of values inside $\N^n$. In this section we compare it with results that only use the pull-back algebra $f^*\Ocal_p$ up to abstract isomorphism, such as the theorem of Gaffney and Wall recalled in the introduction. The abstract algebra recovers $\Gamma_f$ as an abstract monoid (\cref{prop:abstract}), but in general not its position in $\N^n$. For finite, generically one-to-one germs, both data coincide (\cref{cor:finite}).

\subsection{The local isomorphism theorem}

The following result records the consequence of \cite[Corollary 3.3]{GPGS2004} that we use. It is a local counterpart of the isomorphism theorem for monoid rings \cite{Gubeladze1998}.

\begin{proposition}[Gonz\'alez P\'erez--Gonzalez-Sprinberg]\label{prop:abstract}
Let $\Gamma\subseteq\N^n$ and $\Gamma'\subseteq\N^{n'}$ be finitely generated submonoids. Then
\[
\Ocal_n^\Gamma\cong\Ocal_{n'}^{\Gamma'}\text{ as $\CC$-algebras}
\quad\Longleftrightarrow\quad
\Gamma\cong\Gamma'\text{ as monoids}.
\]
\end{proposition}
\begin{proof}
The direct implication is \cite[Corollary 3.3]{GPGS2004}; we only explain how it applies here. The analytic algebras $\Ocal_n^\Gamma$ and $\Ocal_{n'}^{\Gamma'}$ are the local rings of the affine toric varieties with coordinate rings $\CC[\Gamma]$ and $\CC[\Gamma']$ at their zero-dimensional orbits. Their lattices are the subgroups generated by $\Gamma$ and $\Gamma'$, which need not be the whole of $\ZZ^n$ and $\ZZ^{n'}$. An isomorphism of $\CC$-algebras between them is local and induces an isomorphism of their completions, so \cite[Corollary 3.3]{GPGS2004}, which allows non-normal toric varieties, gives a monoid isomorphism $\Gamma\cong\Gamma'$.

Conversely, a monoid isomorphism $\theta\colon\Gamma\to\Gamma'$ induces the map
\[
\Ocal_n^\Gamma\longrightarrow\Ocal_{n'}^{\Gamma'},\qquad
\sum_{\abm\in\Gamma} c_{\abm}\xbm^{\abm}\longmapsto\sum_{\abm\in\Gamma} c_{\abm}\ybm^{\theta(\abm)},
\]
where $\ybm=(y_1,\ldots,y_{n'})$. Since $\Gamma$ is finitely generated, $|\theta(\abm)|$ is bounded above and below by positive constant multiples of $|\abm|$, so this map and its inverse preserve convergence.
\end{proof}

By \cref{lem:pullback}, for arbitrary monomial germs $f\colon(\CC^n,0)\to(\CC^p,0)$ and $g\colon(\CC^{n'},0)\to(\CC^{p'},0)$ this gives
\[
f^*\Ocal_p\cong g^*\Ocal_{p'}\text{ as $\CC$-algebras}
\quad\Longleftrightarrow\quad
\Gamma_f\cong\Gamma_g\text{ as monoids}.
\]
Thus the abstract pull-back algebra determines the abstract monoid $\Gamma_f$, even when $f$ is not finite, but in general not its position in $\N^n$. For instance, the germs $(x^2,y,0)$ and $(x,y,0)$ of \cref{ex:stuped:D} have isomorphic semigroups of values $\langle(2,0),(0,1)\rangle\cong\N^2$ and $\langle(1,0),(0,1)\rangle=\N^2$, but they are not $\Ascr$-equivalent.

\subsection{Finite, generically one-to-one germs}

We now show that, for finite and generically one-to-one monomial germs, the abstract and the embedded data coincide. We first express both conditions in terms of the semigroup of values.

\begin{theorem}\label{lem:finite-birational}
Let $f\colon(\CC^n,0)\to(\CC^p,0)$ be a monomial germ. Then
\begin{equation}\label{eq:finite}
f\text{ is finite}
\;\Longleftrightarrow\;
\text{for every }i\in[n],\ k_i\ebm_i\in\Gamma_f\text{ for some }k_i>0.
\end{equation}
Moreover, if $f$ is finite, then
\begin{equation}\label{eq:birational}
f\text{ is generically one-to-one}
\;\Longleftrightarrow\;
\Gamma_f\text{ generates }\ZZ^n\text{ as a group}.
\end{equation}
\end{theorem}
\begin{proof}
A germ is finite if and only if $f^{-1}(0)=\{0\}$ as germs. Since the ideal generated by the coordinates of $f$ is monomial, its zero set is the origin exactly when it contains a pure power of each variable. Moreover, an element of $\Gamma_f$ of the form $k\ebm_i$ can only be a sum of exponents of $f$ of the same form, so the same criterion applies to $\Gamma_f$. This proves the first part stated in \cref{eq:finite}.

Now let $f$ be finite, and let $L\subseteq\ZZ^n$ be the subgroup generated by $\Gamma_f$, which has rank $n$ by the first part. Write $f=(b_1\xbm^{\abm^{(1)}},\ldots,b_p\xbm^{\abm^{(p)}})$ as in \cref{sec:monomial}. For $\xbm,\ybm\in(\CC^*)^n$, we have $f(\xbm)=f(\ybm)$ if and only if $\xbm^{\abm^{(i)}}=\ybm^{\abm^{(i)}}$ for every $i$ with $b_i\neq0$. Since $\abm\mapsto\tbm^{\abm}$ is a group homomorphism $\ZZ^n\to\CC^*$ for every $\tbm\in(\CC^*)^n$, and these exponents $\abm^{(i)}$ generate $L$, this holds if and only if the coordinate-wise quotient $\tbm=(y_1/x_1,\ldots,y_n/x_n)$ belongs to
\[
K=\{\tbm\in(\CC^*)^n:\tbm^{\abm}=1\text{ for every }\abm\in L\}.
\]
Hence the fibre of $f$ through $\xbm$ is $\{\tbm\xbm:\tbm\in K\}$, which has $|K|$ points. A point $\tbm\in(\CC^*)^n$ is the same as the homomorphism $\ZZ^n\to\CC^*$, $\abm\mapsto\tbm^{\abm}$, and $\tbm\in K$ if and only if this homomorphism factors through $\ZZ^n/L$; thus $K\cong\operatorname{Hom}(\ZZ^n/L,\CC^*)$, see \cite[Proposition 1.3.18(a)]{CoxLittleSchenck2011}. By the Smith normal form (see, e.g., \cite[Chapter III, Theorem 7.8]{Lang2002}), there is a basis of $\ZZ^n$ in which $L=d_1\ZZ\oplus\cdots\oplus d_n\ZZ$, so $\ZZ^n/L\cong\bigoplus_{j=1}^n\ZZ/d_j\ZZ$; since a homomorphism $\ZZ/d\ZZ\to\CC^*$ is the choice of a $d$-th root of unity, $|K|=d_1\cdots d_n=[\ZZ^n:L]$. Since $t_i^{k_i}=1$, the coordinates of each $\tbm$ are roots of unity, so multiplication by $\tbm$ preserves the germ. Thus $f$ is generically one-to-one if and only if $L=\ZZ^n$, which proves the second part, \cref{eq:birational}.
\end{proof}

\begin{corollary}\label{cor:finite}
For finite, generically one-to-one monomial germs $f,g\colon(\CC^n,0)\to(\CC^p,0)$, the following are equivalent:
\begin{enumerate}[(i)]
\item $f\sim_\Ascr g$;
\item $f^*\Ocal_p\cong g^*\Ocal_p$ as $\CC$-algebras;
\item $\Gamma_f\cong\Gamma_g$ as monoids;
\item $\Gamma_g=\sigma_*\Gamma_f$ for some $\sigma\in S_n$.
\end{enumerate}
\end{corollary}
\begin{proof}
The equivalence (i)$\Leftrightarrow$(iv) is \cref{thm:main}, and (ii)$\Leftrightarrow$(iii) follows from \cref{lem:pullback} and \cref{prop:abstract}. Clearly (iv) implies (iii), so it remains to prove that (iii) implies (iv).

Let $\theta\colon\Gamma_f\to\Gamma_g$ be a monoid isomorphism. By \eqref{eq:birational} in \cref{lem:finite-birational}, both monoids generate $\ZZ^n$, so $\theta$ extends to a group automorphism $U$ of $\ZZ^n$. By \eqref{eq:finite} in \cref{lem:finite-birational}, every $\abm\in\N^n$ has a positive multiple in $\Gamma_f$, so
\[
\N^n=\{\abm\in\ZZ^n: k\abm\in\Gamma_f\text{ for some }k\geq1\},
\]
and similarly for $\Gamma_g$. Since $U(\Gamma_f)=\Gamma_g$, it follows that $U(\N^n)=\N^n$. Hence $U$ permutes the indecomposable elements of $\N^n$, which are $\ebm_1,\ldots,\ebm_n$. Therefore $U$ is a permutation matrix, that is, $U=\sigma_*$ for some $\sigma\in S_n$, and $\Gamma_g=U(\Gamma_f)=\sigma_*\Gamma_f$.
\end{proof}

\begin{remark}\label{rem:normalization}
The equivalence of (i) and (ii) in \cref{cor:finite} holds for any two finite and generically one-to-one holomorphic germs $f$ and $g$ from $(\CC^n,0)$ to $(\CC^p,0)$. If $f$ is finite, its image $(X,0)$ is an analytic germ by Remmert's finite mapping theorem (see, for example, \cite[p.~5]{Bell1998}) and $f^*$ induces an isomorphism $\Ocal_{X,0}=\Ocal_p/\ker f^*\cong f^*\Ocal_p$; thus (ii) implies that the images of $f$ and $g$ are isomorphic germs. If $f$ is moreover generically one-to-one, then $f\colon(\CC^n,0)\to(X,0)$ is the normalization of $(X,0)$, since $(\CC^n,0)$ is smooth. By uniqueness of normalization, an isomorphism $f^*\Ocal_p\cong g^*\Ocal_p$ extends to an automorphism $\phi^*$ of $\Ocal_n$, for a source biholomorphism $\phi$, with $\phi^*(f^*\Ocal_p)=g^*\Ocal_p$, and \eqref{eq:relative} gives $f\sim_\Ascr g$. See \cite[Appendix D]{Mond2020}.
\end{remark}

\begin{example}\label{ex:hypotheses}
Neither hypothesis in \cref{cor:finite} can be omitted. The germ $(x,xy,0)$ is generically one-to-one but not finite, and the germ $(x^2,y,0)$ of \cref{ex:stuped:D} is finite but generically two-to-one. In both cases the pull-back algebra is isomorphic to $\Ocal_2$, which is the pull-back algebra of the immersion $(x,y,0)$: for $(x,xy,0)$ it is $\CC\{x,xy\}$, and for $(x^2,y,0)$ it is $\CC\{x^2,y\}$. However, neither germ is $\Ascr$-equivalent to $(x,y,0)$, since both have differential rank $1$ at the origin (or use \cref{thm:main}).
\end{example}

\noindent \textbf{Funding.} The first-names author was partially supported by Grant PID2025-172404NB-I00 funded by MCIN/AEI/10.13039/501100011033 and by “ERDF A way of making Europe”. The second-named author was funded by the project AlgHOF 101202161, HORIZON-MSCA-2024-PF-01 (Funded by the European Union. Views and opinions expressed are those of the author(s) only and do not reflect those of the European Union or the European Commission. Neither the European Union nor the European Commission can be held responsible for them.)

\bibliographystyle{myalpha}
\bibliography{FullBib.bib}

\end{document}